\magnification=\magstep1
\hsize=16.5 true cm 
\vsize=23.6 true cm
\font\bff=cmbx10 scaled \magstep1

\font\bffg=cmbx10 scaled \magstep3

\parindent0cm
\def\cl{\centerline}           %
\def\rl{\rightline}            %
\def\bp{\bigskip}              %
\def\mp{\medskip}              %
\def\sp{\smallskip}            %
          %
\font\boldmas=msbm10           %
\def\Bbb#1{\hbox{\boldmas #1}} %
\def\Q{\Bbb Q}                 %
\def\R{\Bbb R}                 %
\def\C{\Bbb C}                 %
\def\N{\Bbb N}                 %
\def\Z{\Bbb Z}                 %
\def\L{\Bbb L}                 %
\cl{\bffg Evasive field extensions}
\bp\mp
\cl{\bff Gerald Kuba}
\bp\bp\bp

{\bff 1. Fields and functions}
\mp
As usual, $\,|S|\,$ is the cardinal number of the set $\,S\,$.
In particular, $\,|\Q|=\aleph_0<2^{\aleph_0}=|\C|\,$.
 It is plain that 
a subfield $\,K\,$ of $\,\C\,$ is a {\it dense} subset of the plane
if and only if $\,K\not\subset\R\,$. 
\sp
{\it Does there exists a dense subfield  of $\,\C\,$
that is the graph of a function from $\,D\subset\R\,$ to $\R$?}
\mp
If $\,G\,$ is a subgroup of $\,(\C,+)\,$ and $\,h\subset\C\,$
is a straight line and $\,|G\cap h|=1\,$ then it is plain that 
$\,|G\cap g|\leq 1\,$ for all lines $\,g\subset\C\,$ parallel to $\,h\,$.
So our question is answered in the affirmative if we can track down 
a subfield $\,K\,$ of $\,\C\,$ such that $\,K\not\subset\R\,$
and $\,K\setminus\{0\}\,$ is disjoint from the imaginary axis $\,i\R\,$.
As we will see, this can 
be accomplished with the heavy supplement 
$\,|K\setminus\R|=2^{\aleph_0}\,$.
However, a countable field $\,K\,$ as desired can easily be tracked down 
as follows. 
\mp
Consider the countable quotient field $\,\Q(X)\,$ of 
the polynomial ring $\,\Q[X]\,$. 
Let us regard the members of $\,\Q(X)\,$
as meromorphic functions with only finitely many poles.
Put 
\sp
\cl{$\,U\;:=\;
\bigcup\,\{\,f^{-1}(h)\;|\;0\not=f\in \Q(X)\,\}\,$}
\sp
where $\,h=i\R\,$ is the imaginary axis.
By the open mapping theorem, $\,f^{-1}(h)\,$ is nowhere dense
in $\,\C\,$ for every non-zero $\,f\in \Q(X)\,$. 
Thus $\,U\,$ is a meager subset of $\,\C\,$ and hence 
$\,\C\setminus(U\cup\R)\,$ is nonempty.
So we can choose $\,t\,$ in the set $\,\C\setminus(U\cup\R)\,$.
Then $\,f(t)\not\in h\,$ for every non-zero $\,f\in \Q(X)\,$. 
Therefore, the extension field $\,K=\Q(t)\,$ of $\,\Q\,$
satisfies $\,K\not\subset\R\,$ and 
$\,(K\setminus\Q)\cap h=\emptyset\,$
and hence $\,K\cap h=\{0\}\,$.
\sp
The field $\,\Q(t)\,$ is necessarily a transcendental extension 
of $\,\Q\,$ because $\,t\,$ cannot be algebraic over $\,\Q\,$
in view of $\,0\in h\,$ and $\,p(t)\not\in h\,$
whenever $\,0\not=p(X)\in\Q[X]\,$.
\bp
{\bff 2. Fields and lines}
\mp
The following proposition proves the existence
of a subfield $\,K\,$ of $\,\C\,$ such that $\,|K\setminus\R|=2^{\aleph_0}\,$ 
(and hence $\,K\,$ is dense in the plane) and $\,K\,$ 
is the graph of a function from $\,D\subset\R\,$ to $\R$.
\mp
{\bf Proposition 1.} {\it There exists a subfield $\,K\,$ of $\,\C\,$
such that $\,|K|=2^{\aleph_0}\,$ and $\,K\setminus\{0\}\,$ 
is disjoint from the imaginary axis $\,i\R\,$ and 
$\,K\setminus\Q\,$ is disjoint from the real axis $\,\R\,$.} 
\mp
{\it Remark.} If $K$ is a subfield of $\C$ and $\,g\subset\C\,$ 
is a straight line then $\,|K\cap g|\,$ 
equals either $0$ or $1$ or the infinite cardinal $\,|K\cap\R|\,$. 
(For $\,{u-v\over u-w}\in\R\,$ whenever
$\,u,v,w\in g\,$ and $\,u\not=w\,$.)
In particular, if $\,K\cap\R=\Q\,$ (as in Proposition~1) then 
the intersection of $\,K\,$ and a straight line is always countable.
If $\,K\cap(i\R)=\{0\}\,$ (as in Proposition~1) then
$\,|K\cap C|\in\{0,2\}\,$ for every circle $\,C\subset\C\,$
with center $\,0\,$. (For 
$\,{\rm Re}(z_1z_2^{-1}-z_2z_1^{-1})=0\,$ 
if $\,|z_1|=|z_2|>0\,$.)
As a nice consequence, if $\,K\,$ is the field in Proposition 1
then $\,|z|\,$ is irrational for every $\,z\in K\setminus\Q\,$.
\mp
We settle Proposition 1 by applying
the following theorem which shows that
field extensions can be large and still flexible 
in avoiding lines. This makes it also possible that the field $\,K\,$ 
in Proposition 1 satisfies further challenging restrictions, for example 
that $\,\hbox{\rm Re}\,z\,$ and 
$\,\hbox{\rm Im}\,z\,$ 
and $\,(\hbox{\rm Re}\,z)(\hbox{\rm Im}\,z)^{-1}\,$
are transcendental for every $\,z\in K\setminus\Q\,$.
\vfill\eject
\mp\sp
{\bf Theorem 1.} {\it If $\,{\cal G}\,$ is a family of straight lines
in the plane with $\,|{\cal G}|<2^{\aleph_0}\,$
and $\,L\,$ is a subfield of $\,\C\,$ 
with $\,|L|<2^{\aleph_0}\,$
then there exists a subfield $\,K\,$ of $\,\C\,$
such that $\,|K|=2^{\aleph_0}\,$ and $\,K\supset L\,$
and $\;K\cap g=L\cap g\;$ for every $\,g\in{\cal G}\,$.}
\mp\sp
Of course, if $\,S\subset\C\,$ 
and $\,|S|<2^{\aleph_0}\,$ and $\,a\in\C\setminus S\,$
then there are $\,2^{\aleph_0}\,$ straight lines $\,g\subset\C\,$
such that $\,a\in g\,$ and $\,g\cap S=\emptyset\,$.
It is plain that if $\,L\,$ is a subfield of $\,\C\,$ 
with $\,|L|<2^{\aleph_0}\,$ and $\,a\in\C\setminus L\,$
then there are $\,2^{\aleph_0}\,$ straight lines $\,g\subset\C\,$
such that $\,a\in g\,$ and $\,g\cap L=\emptyset\,$.
Concerning the size of the family $\,{\cal G}\,$, the following 
observation is worth mentioning.
\mp\sp
{\bf Proposition 2.} {\it If $\,K\,$ is a 
dense subfield of $\,\C\,$ disjoint from 
one straight line in the plane then there is a set $\,A\subset{[{0,\pi}[}\,$
with $\,|A|=2^{\aleph_0}\,$ such that $\,e^{i\alpha}\,$ is a 
direction vector of $\,2^{\aleph_0}\,$ lines 
disjoint from $\,K\,$ for every $\,\alpha\in A\,$.}
\mp
{\it Proof.} There is nothing to think about if
$\,|K|<2^{\aleph_0}\,$, so assume $\,|K|=2^{\aleph_0}\,$ and 
$\,K\cap g=\emptyset\,$ for a straight line $\,g\subset\C\,$.
Let $\,A\,:=\,\{\,{\rm arg}\,z\;|\;0\not=z\in K\,\}\cap[0,\pi[\,$.
Obviously, if $\,0\not=\theta\in K\,$ 
then the line $\,\theta\cdot g\,$ does not intersect $\,K\,$. 
Since $\,|({\rm arg}\,z)-({\rm arg}\,(-z))|=\pi\,$ 
whenever $\,0\not=z\in\C\,$, we have
$\;|\{\,\theta\cdot g\;|\;0\not=\theta\in K\,\}|=|A|\,$.
Thus $\,e^{i\alpha}\,$ is a 
direction vector of some line
disjoint from $\,K\,$ for every $\,\alpha\in A\,$.
Furthermore, $\,|A|=2^{\aleph_0}\,$. 
Indeed, $\,|A|<|K|\,$ would imply 
$\;|K\cap h|=|K|\;$ for some line $\,h\,$ with $\,0\in h\,$
and hence $\,|K\cap\R|=|K|\,$. Consequently, for $\,z\in K\setminus\R\,$
the translate $\,z+\R\,$ of the real axis contains $\,|K|\,$ points 
from $\,K\,$ and hence $\,|A|\geq |K|\,$ since, of course,
the arguments of distinct numbers in a line parallel 
to (but not equal to) the real axis 
are always distinct.
\sp
Now, to conclude the proof it is enough to find $2^{\aleph_0}$ lines 
parallel to $\,g\,$ disjoint from $\,K\,$.
We distinguish the cases $\,|K\cap\R|=|K|\,$ and 
$\,|K\cap\R|<|K|\,$. If $\,|K\cap\R|=|K|\,$ then $\,|K\cap h|=|K|\,$
for some line $\,h\,$ not parallel to $\,g\,$.
Thus for $\;{\cal H}\,:=\,\{\,z+g\;|\;z\in K\cap h\,\}\;$
we have $\,|{\cal H}|=|K|\,$ and $\,K\cap h'=\emptyset\,$
for every $\,h'\in{\cal H}\,$.
And if $\,|K\cap\R|<|K|\,$ then $\,|K|\,$ lines from 
$\;{\cal G}\,:=\,\{\,z+g\;|\;z\in \C\,\}\;$
must intersect $\,K\,$ (since $\,|K\cap g'|\leq |K\cap\R|\,$
for every $\,g'\in{\cal G}\,$) and hence 
for a choice set $\,S\,$
of $\;\{\,K\cap g'\;|\;g'\in{\cal G}\,\}\setminus\{\emptyset\}\;$
we have $\,K\cap(s+g)=\emptyset\,$ for every $\,s\in S\,$
and $\,|S|=|K|\,$ and $\,s+g\not=s'+g\,$
whenever $\,s,s'\in S\,$ and $\,s\not=s'\,$, {\it q.e.d.}
\mp\sp
{\it Remark.} In view of Proposition~1 there arises the question
whether the graph of a function from $\,\R\,$ to $\,\R\,$
can be a dense subfield of $\,\C\,$.
This question is interesting also because 
the graph of a discontinuous endomorphism of the vector space 
$\,\R\,$ over $\,\Q\,$ is a {\it dense subgroup} of $\,(\C,+)\,$, see 
Theorem~3 in [2] Ch.~9. 
\bp\mp
{\bff 3. Fields and meager sets}
\mp
Naturally, if $\,{\cal G}\,$ in Theorem 1 is countable 
then $\,M=\bigcup{\cal G}\,$ is a {\it meager} subset of the plane.
By Theorem 1 there exists a subfield $\,K\,$ of $\,\C\,$
such that $\,|K|=2^{\aleph_0}\,$ and 
$\;(K\setminus \Q)\cap M=\emptyset\,$. 
There arises the question whether this can be accomplished for 
arbitrary meager sets $\,M\subset\C\,$. 
What we can prove is the following theorem.
\mp
{\bf Theorem 2.} {\it For every meager set $\,M\subset\C\,$
and every countable subfield $\,L\,$ of $\,\C\,$
there exists an uncountable subfield $\,K\,$ of $\,\C\,$
such that $\,K\supset L\,$ and $\,(K\setminus L)\cap M=\emptyset\,$.} 
\mp
Unfortunately, $\,|K|=2^{\aleph_0}\,$ cannot be achieved 
in Theorem 2. More precisely, it cannot be achieved within the scope 
of the ZFC axioms. Of course, if we would assume the 
Continuum Hypothesis then Theorem 1 would be a trivial 
consequence of Theorem 2 and hence, as we will see, much easier to 
be verified. Concerning the discrepancy 
between Theorem 1 and Theorem 2 it is worth mentioning  
that it is consistent with ZFC that there exist $\,2^{\aleph_0}\,$ 
cardinal numbers $\,\kappa\,$ with $\,\aleph_0<\kappa<2^{\aleph_0}\,$. 
\bp
{\bff 4. Proof of Theorem 2} 
\mp
A main part of the proof of Theorem 1 can be carried out 
simultaneously with the proof of Theorem 2. 
Let $\,L\,$ be a subfield of $\,\C\,$ and
let $\,{\cal G}\,$ be a family of nowhere dense, {\it closed} subsets 
of the plane. 
Let $\,{\cal F}\,$ denote the family of all 
subfields $\,F\,$ of $\,\C\,$ 
such that $\,F\supset L\,$ and
$\;(F\setminus L)\cap \bigcup{\cal G}\,=\,\emptyset\,$. 
Let $\,\kappa\,$ be a cardinal number
satisfying $\,\aleph_0<\kappa\leq 2^{\aleph_0}\,$
and assume $\,|{\cal G}|<\kappa\,$ and $\,|L|<\kappa\,$.
So if $\,\kappa=\aleph_1\,$ then $\,L\,$ and $\,{\cal G}\,$ 
are countable and hence $\,\bigcup{\cal G}\,$ is meager.
Obviously, $\,L\in{\cal F}\,$ and $\,\bigcup{\cal K}\in{\cal F}\,$ 
whenever $\,{\cal K}\subset{\cal F}\,$ is a nonempty chain.
Therefore, by applying Zorn's Lemma we can 
choose a {\it maximal} field $\,K\,$
in $\,{\cal F}\,$. Considering the case $\,\kappa=\aleph_1\,$,
this choice finishes the proof of Theorem 2 because 
$\,|K|\geq\kappa\,$ is a consequence of 
\sp
($*$)\quad {\it A field $\,F\in{\cal F}\,$ with $\,|F|<\kappa\,$
cannot be maximal in $\,{\cal F}\,$.}
\sp
In order to prove ($*$) let $\,F\in{\cal F}\,$ with $\,|F|<\kappa\,$
and let $\,{\cal R}\,$ be the quotient field of 
the polynomial ring over $\,F\,$ in one indeterminate. 
Then $\,|{\cal R}|=|F|<\kappa\,$.
Let us regard the members of $\,{\cal R}\,$
as meromorphic functions with only finitely many poles.
Let $\,{\cal R}^*\,$ be the set of all {\it non-constant} 
functions in the family $\,{\cal R}\,$. We claim that 
\sp
\cl{$\;U\;=\;
\bigcup\,\{\,f^{-1}(\{0\}\cup G)\;|\;f\in{\cal R}^*,\;g\in{\cal G}\,\}\;$}
\sp
is a proper subset of $\,\C\,$.
Then by selecting a number $\,t\,$ in $\,\C\setminus U\,$
we have $\;f(t)\not\in G\;$ whenever $\,f\in{\cal R}^*\,$
and $\,g\in{\cal G}\,$ and hence the field extension $\,F(t)\,$    
lies in the family $\,{\cal F}\,$. This proves ($*$)
 because $\,F(t)\,$ is a proper extension
of $\,F\,$ since $\,t\,$ is transcendental over $\,F\,$.
(By including $\,\{0\}\,$ in the definition of $\,U\,$
we took care that $\,p(t)=0\,$ is impossible for a polynomial 
$\,p\in{\cal R}^*\,$.) So it remains to verify $\,U\not=\C\,$.
\mp
If $\,A\,$ is a nowhere dense and closed subset of $\,\C\,$
then, by the open mapping theorem, 
$\,f^{-1}(A)\,$ is a nowhere dense subset of the plane
for every $\,f\in{\cal R}^*\,$. Naturally, the following statement is true 
for the cardinal number $\,\kappa=\aleph_1\,$.
\sp
($\diamond$)$\;${\it The plane cannot be covered by fewer than $\,\kappa\,$ 
nowhere dense sets.}                                                           
\sp
Thus for $\,\kappa=\aleph_1\,$ 
we derive $\,U\not=\C\,$ from ($\diamond$) 
due to $\,|{\cal R}^*\!\times\!{\cal G}|<\kappa\,$.
This concludes the proof of Theorem 2.
\bp
{\bff 5. Proof of Theorem 1}
\mp
If ($\diamond$) were true for $\,\kappa=2^{\aleph_0}\,$ 
then the proof of Theorem 1 would already be finished. 
It is well-known that  ($\diamond$) is unprovable for 
$\,\kappa=2^{\aleph_0}\,$. So in order to 
conclude the proof of 
Theorem 1 we need another argument to verify
$\,U\not=\C\,$ for $\,\kappa=2^{\aleph_0}\,$
under the assumption that $\,{\cal G}\,$
is a family of straight lines in the plane 
with $\,|{\cal G}|<2^{\aleph_0}\,$.
In order to find an argument as desired we need two lemmas.
\mp
{\bf Lemma 1.} {\it If $\,f:\,\C\setminus\Omega\,\to\,\C\;$ 
is a rational function where $\,\Omega\,$ is the finite set of 
all poles of $\,f\,$ and $\,g,h\subset\C\,$ are straight lines
then either $\;h\cap f^{-1}(g)\;$ is a finite set 
or $\;h\cap f^{-1}(g)=h\setminus\Omega\,$.}
\mp
{\it Proof.} 
Let $\,h=u+e^{i\alpha}\R\,$ and $\,g=v+e^{i\beta}\R\,$
with $\,u,v\in\C\,$ and $\,\alpha,\beta\in\R\,$.
Consider the rational function 
$\;\tilde f(z)\,=\,(f(u+e^{i\alpha}z)-v)e^{-i\beta}\;$
where the set of all poles of $\,\tilde f\,$
is $\;\tilde\Omega=\{\,z\in\C\;|\;u+e^{i\alpha}z\in \Omega\,\}\,$.
Suppose that $\,h\cap f^{-1}(g)\,$ is an infinite subset of $\,h\,$.
Then $\,\tilde f(x)\in\R\,$ for every $\,x\,$ in the 
infinite subset 
$\;X\,=\,\{\,x\in\R\;|\;u+e^{i\alpha}x\in h\cap f^{-1}(g)\,\}\;$
of the real line.
Let $\,p,q\,$ be polynomials 
such that $\,\tilde f(z)=p(z)/q(z)\,$
for every $\,z\in\C\setminus \tilde\Omega\,$.
Then $\,\tilde f(z)=p(z)\overline{q(z)}|q(z)|^{-2}\,$
for every $\,z\in\C\setminus \tilde\Omega\,$.
Let $\,r\,$ be a {\it real} polynomial 
such that $\,r(t)\,$ coincides with the 
imaginary part of $\,p(t)\overline{q(t)}\,$ for every 
$\,t\in\R\,$. From $\,\tilde f(x)\in \R\,$ for every 
 $\,x\in X\,$ we conclude $\,r(x)=0\,$ for the infinitely many reals $\,x\,$
in the set $\,X\,$.  
This is only possible if $\,r\,$ is the zero-polynomial.
Consequently, 
$\,\tilde f(t)\in \R\,$ for every $\,t\in \R\setminus\tilde\Omega\,$.
In other words, $\,f(z)\in g\,$ for every 
$\,z\in h\setminus \Omega\,$ and hence  $\;h\cap f^{-1}(g)=h\setminus\Omega\,$,
{\it q.e.d.} 
\mp\sp
{\bf Lemma 2.} {\it If $\,f:\,\C\setminus\Omega\,\to\,\C\;$ 
is a non-constant meromorphic function 
where $\,\Omega\,$ is the countable set of 
all poles of $\,f\,$ then for every  straight line
$\,g\subset\C\,$ the set $\;\Omega\cup f^{-1}(g)\;$ contains only countably 
many straight lines.}
\mp
{\it Proof.} Let $\,Z\,$ be the set of all zeros of the derivative of $\,f\,$.
Naturally, $\;Y\,:=\,\Omega\cup Z\;$ is countable and 
$\,\C\setminus Y\,$ is an open (and connected) subset of $\,\C\,$.
Let $\,{\cal L}\,$ be the family of all
straight lines contained in $\,\Omega\cup f^{-1}(g)\,$ and
suppose on the contrary that $\,{\cal L}\,$ is uncountable.
Then for each $\,z\in \C\setminus Y\,$
we can find an open disk $\,D_z\,$ about $\,z\,$ disjoint from $\,Y\,$ 
such that $\,f\,$ restricted to $\,D_z\,$ is injective.
Of course, the open cover $\;\{\,D_z\;|\;z\in\C\setminus Y\,\}\;$
of $\,\C\setminus Y\,$ has a countable subcover $\,{\cal D}\,$.
\sp
Let $\;\varphi(D)\,=\,\{\,h\in{\cal L}\;|\;h\cap D\not=\emptyset\,\}\;$
for each $\,D\in{\cal D}\,$.
Trivially, $\;|{\cal L}|\leq |\bigcup\{\varphi(D)\,|\,D\in{\cal D}\}|\,$.
Therefore, since $\,|{\cal L}|>\aleph_0\,$ by assumption, 
we can choose $\,D\in{\cal D}\,$ such that 
$\,|\varphi(D)|>\aleph_0\,$.
Of course, $\,h\cap D\,$ is a nondegenerate
straight line segment for each $\,h\in\varphi(D)\,$.
Since $\,f\,$ is injective 
on the subset $\,D\cap\bigcup\varphi(D)\,$ of $\,f^{-1}(g)\,$, 
the family $\;\{\,f(h\cap D)\;|\;h\in\varphi(D)\,\}\;$
is uncountable and consists 
of infinite connected subsets of the line $\,g\,$.
Moreover, the intersection of two such {\it intervals} in $\,g\,$
has at most one element since trivially $\,|l_1\cap l_2|\leq 1\,$ for distinct
$\,l_1,l_2\in{\cal L}\,$. This obvious      
absurdity repudiates the assumption $\,|{\cal L}|>\aleph_0\,$, {\it q.e.d.}
\bp\sp
In order to conclude the proof of Theorem 1 put $\,\kappa=2^{\aleph_0}\,$
in Section 4 and assume that $\,{\cal G}\,$
is a family of straight lines in the plane 
with $\,|{\cal G}|<2^{\aleph_0}\,$.
For every $\,f\in{\cal R}^*\,$ and $\,g\in{\cal G}\,$
let $\,\Omega_f\,$ be the set of all poles of $\,f\,$
and let $\,{\cal L}(f,g)\,$ be the family of all
straight lines contained in $\,\Omega_f\cup f^{-1}(g)\,$. 
By Lemma 2 the family $\,{\cal L}(f,g)\,$ is always countable
and hence $\;|{\cal R}^*\!\times\!{\cal G}|<2^{\aleph_0}\;$
implies that the size of the family 
$\;\bigcup\{\,{\cal L}(f,g)\;|\;
f\in{\cal R}^*,\,g\in{\cal G}\,\}\;$ is smaller than $\,2^{\aleph_0}$.
Consequently, since there trivially are 
$\,2^{\aleph_0}\,$ lines in the plane, 
we can choose a line $\,h\subset\C\,$ 
such that if $\,f\in{\cal R}^*\,$ and $\,g\in{\cal G}\,$ then 
$\;h\,\not\subset\,\Omega_f\cup f^{-1}(g)\;$ 
and hence $\,h\cap f^{-1}(g)\,$ is finite by Lemma 1, 
while, naturally, $\,f^{-1}(\{0\})\,$ is also finite. 
So $\;h\cap f^{-1}(\{0\}\cup g)\;$ is finite for every rational function
$\,f\in{\cal R}^*\,$ and every line $\,g\in{\cal G}\,$.
Therefore, $\;|h\cap U|\leq |\N\!\times\!{\cal R}^*\!\times\!{\cal G}|<
2^{\aleph_0}=|h|\;$ and hence $\,U\not=\C\,$.
This concludes the proof of Theorem 1.
\bp
{\bff 6. Real field extensions}
\mp
It is small wonder that Theorem 2
remains true if $\,\C\,$ is replaced with $\,\R\,$.
Moreover, the following theorem is worth mentioning. 
\mp\sp
{\bf Theorem 3.} {\it If $\,L\,$ is a countable subfield of $\,\R\,$
and $\,S\subset\R\,$ is either meager or 
a Lebesgue null set then there exists 
an uncountable subfield $\,K\,$ of $\,\R\,$
such that $\;(K\setminus L)\cap S=\emptyset\;$
and $\,K\supset L\,$.}
\mp
{\it Proof.} In view of the previous considerations it is enough 
to verify that if $\,f\,$ is a non-constant rational function 
with real coefficients then 
$\,f^{-1}(S)\,$ is null whenever $\,S\subset\R\,$ is null
and $\,f^{-1}(A)\,$ is nowhere dense in $\,\R\,$
whenever $\,A\subset\R\,$ is closed with 
empty interior. The second case is immediately settled 
by the continuity of $\,f\,$. 
(If $\,I\,$ is a nondegenerate interval not containing a pole 
of $\,f\,$ then $\,f(I)\,$ is a nondegenerate interval.)
\sp
In order to settle the first case we need a deeper
argument since continuity of $\,f\,$ and finiteness of $\,f^{-1}(\{y\})\,$
for every $\,y\in\R\,$ are not sufficient to enforce
that $\,f^{-1}(S)\,$ is null. Let $\,E\,$ be the finite set of all poles 
of $\,f\,$. Then 
$\,f\,$ is defined and {\it continuously differentiable}
on $\,\R\setminus E\,$.
Of course, $\,f'\,$ has only finitely many 
zeros. Thus $\,f\,$ is piecewise strictly monotonic on $\,\R\setminus E\,$
with finitely many pieces.  
Consequently, $\,f^{-1}(S)\,$ is the union of finitely 
many sets $\,g_k(S)\,$ and one finite set
where each $\,g_k\,$ is a strictly monotonic function
defined and differentiable on an open interval.
Thus by applying [1] 18.48(b) all sets
$\,g_k(S)\,$ must be null, whence $\,f^{-1}(S)\,$ is null,
{\it q.e.d.}
\bp
There is a nice consequence of Theorem 3 worth mentioning. 
Let $\,\L\,$ denote the set of all {\it Liouville numbers}. 
(So $\,\xi\in\L\,$ if and only if $\,\xi\in\R\,$
and for every $\,n\in\N\,$ there are infinitely many 
$\,(p,q)\in \Z\!\times\!\N\,$ satisfying $\;|\xi-pq^{-1}|<q^{-n}\,.$)
It is well-known that every number in $\,\L\,$ is transcendental 
and $\,\L\,$ is a Lebesgue null set, 
whereas $\,\R\setminus\L\,$ is a meager subset of the real line.
(As a trivial consequence, both sets $\,\L\,$ and $\,\R\setminus\L\,$
are uncountable. Moreover, $\,|\L|=|\R\setminus\L|=2^{\aleph_0}\,$
since $\,\R\setminus S\,$ must contain 
a perfect set if $\,S\subset\R\,$ is null or meager.)
 Thus from Theorem 3 we derive     
\mp
{\bf Corollary 1.} {\it There exists an uncountable 
set $\,\Lambda\,$ of {\it Liouville numbers} 
and an uncountable set $\,T\subset\R\,$ 
of transcendental non-Liouville numbers such that 
$\,\Lambda\cup\Q\,$ and $\,T\cup\Q\,$ are subfields of $\,\R\,$.}
\mp
In particular, the uncountable field $\,\Lambda\cup\Q\,$ is null 
and the uncountable field $\,T\cup\Q\,$ is meager. 
As proved in [5], $\,|\Lambda\cup\Q|=2^{\aleph_0}\,$ can be achieved
in Corollary 1. Whether Corollary 1 is true with 
the addition $\,|T\cup\Q|=2^{\aleph_0}\,$ is an interesting question.
It is well-known that a proper subfield of $\,\R\,$ 
is either null or non-measurable.                   
Thus Corollary 1 might be true with the addition 
that the field $\,T\cup\Q\,$ is non-measurable.
(This would imply $\,|T\cup\Q|=2^{\aleph_0}\,$ because 
the existence of a non-measurable set 
$\,S\subset\R\,$ with $\,|S|<2^{\aleph_0}\,$
would refute Martin's axiom.)
\mp
{\it Remark.} Natural examples of non-measurable subfields of $\,\R\,$ 
can be found with the help of {\it Bernstein sets.}
(A subset $\,B\,$ of $\,\R^n\,$ is a Bernstein 
set if neither $\,B\,$ nor $\,\R^n\setminus B\,$ 
contains an uncountable closed set.)
In [4] we construct $\,2^{2^{\aleph_0}}\,$ 
mutually non-isomorphic subfields of $\,\R\,$ which are Bernstein sets 
and hence non-measurable sets.  
\mp\sp
Another consequence of Theorem 3 worth mentioning
is the following. (A real number is {\it normal} if 
it is normal to every integer basis $\,b\geq 2\,$, see [3].) 
\mp
{\bf Corollary 2.} (i) {\it $\,\R$ has two uncountable subfields 
$\,K_1,K_2\,$ such that every irrational element of $K_1$
is a normal number, whereas no element of $K_2$ is 
normal to any integer basis $\,b\geq 2\,$;}
(ii) {\it $\,\R$ has two uncountable subrings 
$\,R_1,R_2\,$ which are vector spaces over $\Q$
such that every element of $\,R_1\setminus\{0\}\,$
is a transcendental normal number, whereas every element of 
$\,R_2\setminus\{0\}\,$ is 
transcendental and not normal to any integer basis $\,b\geq 2\,$.}
\mp  
{\it Proof.} For every integer $\,b\geq 2\,$ 
let $\,N_b\,$ be the set of all reals normal to 
the basis $b$. It is well-known (see [3]) that every set $\,\R\setminus N_b\,$
is a Lebesgue null set and every set $\,N_b\,$ is meager. 
Thus by Theorem 3 (with $\,L=\Q\,$) we 
can find two uncountable subfields $\,K_1,K_2\,$ of $\,\R\,$
such that $\,K_1\setminus \Q\,$ is disjoint from 
the Lebesgue null set 
$\,\R\setminus \bigcap_{b=2}^\infty N_b\,$
and $\,K_2\,$ is disjoint from the meager set 
$\,\bigcup_{b=2}^\infty N_b\,$ (which contains only irrational 
numbers). This proves (i). Consequently, we obtain (ii) 
in view of the following lemma and the well-known fact
that $\,rx\,$ is normal to the base $\,b\,$ 
if $\,0\not=r\in\Q\,$ and $\,x\in\R\,$ is normal to the base $\,b\,$.
(Equivalently, $\,rx\,$ is not normal to the base $\,b\,$ 
if $\,0\not=r\in\Q\,$ and $\,x\in\R\,$ is not normal to the base $\,b\,$.)
\mp
{\bf Lemma 3.} {\it Every uncountable field 
of characteristic $0$ has an equipotent subring $\,R\,$ 
which is a vector space over $\Q$ such that 
every nonzero element of $R$ is transcendental over $\Q$.}
\mp
{\it Proof.} Let $\,K\,$ be an uncountable field 
of characteristic $0$.
Let $\,B\,$ be a transcendence base of $\,K\,$ over 
the prime field $\,\Q\,$.
Trivially, $\,|B|=|K|\,$. 
Finally, let $\,R\,$ be the subring of $\,K\,$
generated by the elements of the 
set $\,\{\,n^{-1}b\;|\;n\in\N,\;b\in B\,\}\,$.
It is evident that the ring $\,R\,$ does 
the job, {\it q.e.d.}
\bp
{\bff 7. Connected fields}
\mp
While $\,S\subset\R\,$ and 
$\,|S|<2^{\aleph_0}\,$ does not imply that $\,S\,$ is meager or null,
in Theorem 3 we can easily achieve $\,|K|=2^{\aleph_0}\,$ 
if $\,|S|<2^{\aleph_0}\,$. 
(Put $\,K=L(B)\,$ where $\,B\,$ is a transcendence base
of $\,\R\,$ over the field $\,L(S)\,$.)
There is a noteworthy pendant to this observation 
in the realm of {\it connected} subspaces of the plane.
(Note that if $\,X\subset\R^n\,$ is connected and $\,|X|>1\,$ then 
$\,|X|=2^{\aleph_0}\,$.)
\mp
{\bf Theorem 4.} {\it For every set $\,M\subset\C\,$ with 
$\,|M|<2^{\aleph_0}\,$ and $\,M\cap\Q=\emptyset\,$ 
there exists a dense and connected subfield $\,K$ of $\,\C\,$
such that $\,K\cap M=\emptyset\,$.} 
\mp
{\it Proof.} By transfinite induction we construct 
a well-ordered chain of fields whose union is the desired field $\,K\,$. 
Let $\,\Omega\,$ denote the set of all ordinal numbers smaller 
than the cardinal $\,2^{\aleph_0}$. 
Let $\,{\cal A}\,$ denote the family of all closed sets $\,A\,$ 
in the plane with $\,|A|=2^{\aleph_0}\,$. (We do not use the well-known fact
that $\,{\cal A}\,$ equals the family of all uncountable closed subsets
of $\,\R^2\,$.) Since the plane is a second countable metric space,
$\,|{\cal A}|=2^{\aleph_0}\,$. Hence we can write (without repetition)
$\,{\cal A}\,=\,\{\,A_\alpha\;|\;\alpha\in\Omega\,\}\,$. 
\sp
Assume that for $\,\beta\in \Omega\,$ points $\,z_\alpha\in A_\alpha\,$ 
are already constructed for every ordinal number 
$\,\alpha<\beta\,$ such that the extension field 
$\;K_\beta=\Q(\{\,z_\alpha\;|\;\alpha<\beta\,\})\;$ is disjoint from $\,M\,$. 
This asumption is trivially true for $\,\beta=0\,$
where $\,K_0=\Q\,$.
Let $\,{\cal R}\,$ be the quotient field of 
the polynomial ring over $\,K_\beta\,$ in one indeterminate. 
Then $\,|{\cal R}|=|K_\beta|<2^{\aleph_0}\,$.
(As in Section~4 we regard the members of $\,{\cal R}\,$
as meromorphic functions with only finitely many poles.)
Naturally, $\;|f^{-1}(M)|\leq\max\{\aleph_0,|M|\}\;$
for every $\,f\in{\cal R}\,$ and hence the size of
\sp
\cl{$\;U\;=\;
\bigcup\,\{\,f^{-1}(M)\;|\;f\in{\cal R}\,\}\;$}
\sp
is smaller than $\,2^{\aleph_0}\,$. 
Therefore we can choose a point $\,z\,$ in the set $\,A_\beta\setminus U\,$ 
and we define $\,z_\beta=x\,$.
In doing so we can be sure 
that the field extension $\,K_\beta(z_\beta)\,$ is disjoint from $\,M\,$. 
\sp
In this way we obtain a chain $\,K_\alpha\;(\alpha\in\Omega)\,$
of fields such that the field 
$\;K=\bigcup_{\alpha\in\Omega}K_\alpha=
\Q(\{\,z_\alpha\;|\;\alpha\in\Omega\,\})\;$
satisfies $\,K\cap M=\emptyset\,$
and $\,K\cap A\not=\emptyset\,$ for every $\,A\in{\cal A}\,$.
In particular, since $\,{\cal A}\,$ contains all compact disks,
$\,K\,$ is a dense subset of the plane. 
It remains to verify that $\,K\,$ is a connected subset of the plane. 
\sp
Suppose on the contrary that 
$\,K\,$ is not connected.
Then there exist open sets $\,U_1,U_2\subset \C\,$ 
such that $\;U_i\cap K\not=\emptyset\;$ for $\,i\in\{1,2\}\,$
and $\;K\subset\,U_1\cup U_2\;$ and 
$\;K\cap U_1\cap U_2=\emptyset\;$. 
Since $\,K\,$ is dense, from 
$\;K\cap U_1\cap U_2=\emptyset\;$
we infer $\;U_1\cap U_2=\emptyset\,$.
The closed set $\;A\;:=\;\C\setminus(U_1\cup U_2)\;$
cannot lie in the family $\,{\cal A}\,$ 
since $\,K\cap A=\emptyset\,$. 
Hence $\,|A|<2^{\aleph_0}\,$ and $\,\C\setminus A\,$ is separated by the 
open sets $\,U_1,U_2\,$. This is impossible 
because by considering straight lines it 
is evident that if $\,X\subset\R^2\,$ and 
$\,|X|<2^{\aleph_0}\,$ then $\,\R^2\setminus X\,$ is pathwise connected, {\it q.e.d.}
\bp\sp
{\bff 8. Lindemann fields}
\mp
As usual, $\,\overline{\Q}\,$ 
denotes the field of all algebraic 
complex numbers. Since $\,\pi i\not\in\overline{\Q}\,$, 
the restriction of the complex exponential function to the domain  
$\,\overline{\Q}\,$ is injective. More generally, if 
$\,K\,$ is a subfield of $\,\C\,$ then it is evident that
the mapping $\,z\mapsto e^z\,$
restricted to $\,K\,$ is injective if and only if $\,\pi i\not\in K\,$.
\mp
Let us call a subfield $\,K\,$ of $\,\C\,$ a {\it Lindemann field}
if $\,\pi i\not\in K\,$ and the set $\,\{\,e^z\;|\;z\in K\,\}\,$
is linearly independent over the field $\,K\,$. 
By the famous Lindemann-Weierstrass Theorem, 
$\,\overline{\Q}\,$ is a Lindemann field. 
(In 1882 Lindemann proved that
$\,\{\,e^z\;|\;z\in \overline{\Q}\,\}\,$
is linearly independent over the prime field $\,\Q\,$.
Weierstrass sharpened this independence as one over
the field $\,\overline{\Q}\,$ in 1885.)
Since $\,\overline{\Q}\,$ is countable, there arises a natural question
that is answered by the following theorem
whose proof includes an application of Theorem 1.
\mp
{\bf Theorem 5.} {\it There exist Lindemann fields $\,L_1,L_2\,$ containing 
$\,\overline{\Q}\,$ such that $\,|L_1\cap\R|=2^{\aleph_0}\,$
and $\,|L_2|=2^{\aleph_0}\,$ and $\,L_2\cap\R=\overline{\Q}\cap\R\,$.}     
\mp
{\it Proof.} Let $\,{\cal F}\,$ be the family 
of all subfiels $\,F\,$ of $\,{\Bbb R}\,$ such that
$\,\pi\not\in F\,$ and 
$\,F(i)\supset\overline{\Q}\,$ 
and $\,\{\,e^z\;|\;z\in F(i)\,\}\,$ is
linearly independent over $\,F(i)\,$. By  Lindemann-Weierstrass, 
$\,\overline{\Q}\cap \R\,$ lies in  $\,{\cal F}\,$. 
Obviously, if $\,{\cal L}\subset{\cal F}\,$ is
a nonempty chain then $\,\bigcup{\cal L}\in{\cal F}\,$.
(Of course, $\,(\bigcup{\cal L})(i)=\bigcup\{\,L(i)\;|\;L\in{\cal L}\,\}\,$.)
Thus by Zorn's Lemma we can choose a maximal field $\,K\in {\cal F}\,$.
The field $\,L_1=K(i)\,$ is as desired because $\,K(i)\cap\R=K\,$ and
no field $\,F\in{\cal F}\,$ with 
$\,|F|<{2^{\aleph_0}}\,$ can be maximal. 
\smallskip
Indeed, let $\,F\in{\cal F}\,$ with $\,|F|=\kappa<{2^{\aleph_0}}\,$
and put $\,L=F(i)\,$ 
and consider the field $\,L(X)\,$ of all rational functions over $\,L\,$.
Of course, $\,|L(X)|=|L|=\kappa\,$.
If $\,p_1,...,p_n\,$ are {\it nonzero} elements of $\,L(X)\,$
and $\,q_1,...,q_n\in L(X)\,$ are {\it distinct}
and $\,E\,$ is the finite set of all $\,z\in{\Bbb C}\,$ 
where $\,z\,$ is a pole of some $\,p_i\,$ or $\,q_j\,$
then define 
\smallskip
\centerline{$Z(p_1,...,p_n;q_1,...,q_n)\,=\,
\{\,z\in{\Bbb C}\setminus E\;\,|\,\;
p_1(z)e^{q_1(z)}+\cdots +p_n(z)e^{q_n(z)}=0\,\}\,$.}
\medskip
We claim that $\,Z(\cdots;\cdots)\,$ is always countable.
Assume on the contrary that 
some $\,Z=Z(p_1,...,p_n;q_1,...,q_n)\,$ is uncountable.
As an obvious consequence, $\,Z\,$ has infinitely many accumulation 
points.
Consequently, $\;f(z)=
p_1(z)e^{q_1(z)}+\cdots +p_n(z)e^{q_n(z)}\;$
defines 
a holomorphic function on $\,{\Bbb C}\setminus E\,$
whose zeros have an accumulation point in 
the region $\,{\Bbb C}\setminus E\,$. 
Therefore, $\,f(z)=0\,$ for all $\,z\in{\Bbb C}\setminus E\,$.
Now, put $\,P(z)\,=\,\{p_1(z),...,p_n(z)\}\,$ 
and $\,Q(z)=\{q_1(z),...,q_n(z)\}\,$ for $\,z\in{\Bbb C}\setminus E\,$.
Since $\;p_1\cdots p_n\prod_{i\not=j}(q_i-q_j)\;$
has only finitely many zeros,
we can choose $\,r\in {\Bbb Q}\setminus E\,$ such that 
$\,0\not\in P(r)\,$ and $\,|Q(r)|=n\,$.
Since $\,Q(r)\subset L\,$ and $\,\pi i\not\in L\,$, 
also $\,|\{\,e^z\;|\;z\in Q(r)\,\}|=n\,$. 
Since $\,P(t),Q(t)\subset L\,$ whenever $\,t\in{\Bbb Q}\setminus E\,$, 
the equation $\,f(r)=0\,$ demonstrates that 
$\,\{\,e^x\;|\;x\in Q(r)\,\}\,$ is not linearly independent
over $\,L=F(i)\,$ in contradiction with $\,F\in{\cal F}\,$. 
This proves the claim. 
\medskip
Since always $\,|Z(\cdots;\cdots)|\leq\aleph_0\,$ 
and since $\,|\bigcup_{n=1}^\infty L(X)^{2n}|=\kappa\,$, 
we have $\,|U|\leq\kappa\,$
for the union $\,U\,$ of all the sets $\,Z(\cdots;\cdots)\,$.
Furthermore let $\,H\,$ be the set of all $\,x\in\R\,$ 
where $\,p(x)=\pi i\,$ for some $\,p\in L(X)\,$. 
Of course, $\,|H|\leq |L(X)|\,$.
Thus, $\,|U\cup L\cup H|<{2^{\aleph_0}}\,$ 
and we can chose 
$\,\theta\in {\Bbb R}\setminus(U\cup L\cup H)\,$.
The field $\;L(\theta)\,=\,\{\,p(\theta)\;|\;p\in L(X)\,\}\;$
is a proper extension of $\,L=F(i)\,$ not containing $\,\pi i\,$.
Thus $\,F(\theta)\,$ is a proper extension of $\,F\,$
which lies in the family $\,{\cal F}\,$. 
Hence the field $\,F\,$ is not maximal
and the definition $\,L_1=K(i)\,$ fits.
\mp\sp
In order to define $\,L_2\,$ as desired
let $\,{\Bbb K}\,$ be a dense subfield of $\,\C\,$ with 
$\,|{\Bbb K}\cap\R|=2^{\aleph_0}\,$. Then                                    
there are $\,2^{\aleph_0}\,$ straight lines $\,h\subset\C\,$ 
with $\,|h\cap {\Bbb K}|=2^{\aleph_0}\,$.
(As already pointed out in Section~2, 
$\,|g\cap {\Bbb K}|=|\R\cap {\Bbb K}|=2^{\aleph_0}\,$
for every straight line $\,g\subset\C\,$ with $\,|g\cap {\Bbb K}|\geq 2\,$.
Fix $\,\theta\in{\Bbb K}\setminus\R\,$ and consider
the $\,2^{\aleph_0}\,$ straight lines $\,h\,$ with $\,\theta\in h\,$ 
and $\,h\cap\R\subset{\Bbb K}\,$.)
Therefore, the proof of Theorem 1 shows that 
Theorem 1 remains true if the field $\,\C\,$
is replaced with the field $\,{\Bbb K}\,$.
Consequently, with $\,{\cal G}=\{\R\}\,$
and $\,L=\overline{\Q}\,$ and $\,{\Bbb K}=L_1\,$
we obtain a field $\,L_2\,$ as desired, {\it q.e.d.}

\bp\bp
{\bff References}
\mp
[1] E.~Hewitt and K.~Stromberg, {\it Real and Abstract Analysis}. 
Springer 1965.
\sp
[2] A.B.~Kharazishvili, 
{\it Strange Functions in Real Analysis.} Chapman and Hall 2006. 
\sp
[3] L.~Kuipers and H.~Niederreiter, {\it Uniform distribution 
of sequences}. Wiley \& sons 1974.
\sp
[4] G.~Kuba, {\it Cantor sets and fields of reals.}
Matemati\v cki Vesnik {\bf 74} (4), 249-259 (2022)

\rl{[arXiv:2007.13550]}
\sp
[5] K.~Senthil Kumar, R.~Thangadurei and M.~Waldschmidt,
{\it Liouville numbers, Liouville sets and Liouville fields.}
Proc.~Amer.~Math.~Soc.~{\bf 143}(8), 3215-3229 (2015)

\rl{[arXiv:1312.7151]}

\bp\bp
Gerald Kuba,  

Institute of Mathematics, 

BOKU University, Vienna, Austria. 
\sp
{\sl E-mail:} {\tt gerald.kuba@boku.ac.at}

\end